# A SHARP TOTAL MEAN CURVATURE INEQUALITY IN $\mathbb{R}^3$

MATTIA FOGAGNOLO AND LORENZO MAZZIERI

Abstract. We prove that every nonempty bounded open set $\Omega \subset \mathbb{R}^3$ with smooth boundary satisfies

$$\Big( \int_{\partial\Omega} |\mathrm{H}| \, \mathrm{d}\sigma \Big)^2 \geq 16\pi \, |\partial\Omega|,$$

where $\mathrm{H}$ is the sum of the principal curvatures. Equality holds exactly for round balls. In particular, the classical Minkowski inequality holds for all such sets with mean-convex boundary.

## 1. Introduction and statement of the main results

The classical Minkowski inequality [26] states that every convex body $E \subset \mathbb{R}^3$ with smooth boundary satisfies

$$\Big( \int_{\partial E} \mathrm{H} \, \mathrm{d}\sigma \Big)^2 \geq 16\pi \, |\partial E|, \tag{1.1}$$

where $\mathrm{H}$ is the mean curvature of $\partial E$, computed as the sum of the principal curvatures with respect to the exterior unit normal, and $|\partial E|$ is the area of $\partial E$. Equality holds if and only if $E$ is a round ball.

Without convexity assumptions, the Minkowski inequality is false. Dalphin, Henrot, Masnou and Takahashi showed that the total mean curvature is unbounded from below among simply connected surfaces of class $C^{1,1}$ with prescribed area [10, Theorem 1.2], and Chodosh, Eichmair and Koerber constructed smooth axially symmetric spheres, arbitrarily close to the round sphere in $C^1 \cap W^{2,p}$ for every $1 \leq p < \infty$, for which the inequality fails [8, Theorem 3]. On the other hand, the inequality has been extended to mean-convex star-shaped domains by Guan and Li [16], and to outward minimising domains by Huisken [19], by means of the weak inverse mean curvature flow of [20]; for published accounts see [16, Theorems 2 and 6] and [13, Theorem 2(b) and Theorem 5(V)]. For an arbitrary bounded open set with smooth boundary, the following extended inequality was proved in [2, Theorem 1.1]:

$$\Big( \int_{\partial\Omega} |\mathrm{H}| \, \mathrm{d}\sigma \Big)^2 \geq 16\pi \, |\partial\Omega^*|, \tag{1.2}$$

where $\Omega^*$ is the strictly outward minimising hull of $\Omega$.

The Minkowski inequality has also been studied extensively in ambient spaces other than $\mathbb{R}^3$, often in connection with the Penrose inequality. In the hyperbolic space, after the non-sharp inequality of Gallego and Solanes [14], sharp Alexandrov–Fenchel-type inequalities were obtained by Ge, Wang and Wu [15] for horospherically convex hypersurfaces and, in a weighted form, by de Lima and Girão for star-shaped strictly mean-convex hypersurfaces [9, Theorem 1.1]. Brendle, Hung and Wang [6] proved a sharp Minkowski inequality for mean-convex star-shaped hypersurfaces in the anti-de Sitter–Schwarzschild manifold, by means of a new monotonicity formula along the inverse mean curvature flow. For outward minimising hypersurfaces in the Schwarzschild manifold, the corresponding inequality was proved by Wei [35] through the weak inverse mean curvature flow, and McCormick extended it to asymptotically flat static manifolds, in a weighted form involving the mass [25, Theorem 1.4];

see also Harvie and Wang [17, Theorem 1.3] for the characterisation of the equality case. In complete Riemannian manifolds with nonnegative Ricci curvature and Euclidean volume growth, an optimal Minkowski inequality for every bounded open set with smooth boundary was established in [3, Theorem 1.1], again in terms of the area of the strictly outward minimising hull, by extending the potential-theoretic approach of [2]; see also [1] for the corresponding Willmore-type inequality and [12] for the theory of outward minimising hulls in this setting. In most of these results, as in the Euclidean ones recalled above, the inequality is obtained under some additional assumption on $\partial\Omega$, such as horospherical convexity, star-shapedness or outward minimality.

The main result of this paper shows that, in $\mathbb{R}^3$, the area of the strictly outward minimising hull in (1.2) can be replaced by the area of $\partial\Omega$ itself, without any assumption on $\Omega$.

**Theorem 1.1** (Sharp Total Mean Curvature Inequality)**.** *Let $\Omega \subset \mathbb{R}^3$ be a nonempty bounded open set with smooth boundary. Then*

$$\Big(\int_{\partial\Omega} |\mathrm{H}|\,\mathrm{d}\sigma\Big)^2 \;\geq\; 16\pi\,|\partial\Omega|. \tag{1.3}$$

*Moreover, equality holds if and only if $\Omega$ is a round ball.*

Since $|\partial\Omega^*| \leq |\partial\Omega|$, Theorem 1.1 strengthens (1.2) in $\mathbb{R}^3$. For comparison, the sharp Michael–Simon inequality of Brendle [7, Corollary 2], applied with constant weight to a closed surface, gives $\big(\int_{\partial\Omega} |\mathrm{H}|\,\mathrm{d}\sigma\big)^2 \geq 4\pi|\partial\Omega|$, which is weaker than (1.3) by a factor four, the optimal constant in that inequality being dictated by flat discs rather than by spheres. The inequality (1.3) was previously known for axially symmetric surfaces of spherical type: this is proved by Dalphin, Henrot, Masnou and Takahashi [10, Theorem 1.3], who also list the case of general simply connected surfaces of class $C^{1,1}$ as an open problem [10, Table 1]; see also Li, Wan and Zhang [21, Theorem 1.3], where the same estimate is obtained within their class of axially symmetric surfaces, together with an analogue for the total $(n-2)$-th mean curvature in $\mathbb{R}^n$. It is worth noticing that the absolute value cannot be removed from (1.3): the examples of [10, 8] show precisely that, when $\mathrm{H}$ changes sign, cancellations in $\int_{\partial\Omega} \mathrm{H}\,\mathrm{d}\sigma$ may destroy the inequality. A simple example is given by the spherical shell $\Omega = B_R \setminus \overline{B_r}$, with $0 < r < R$, for which $\int_{\partial\Omega} \mathrm{H}\,\mathrm{d}\sigma = 8\pi(R - r)$ and $|\partial\Omega| = 4\pi(R^2 + r^2)$. On the other hand, when $\mathrm{H} \geq 0$ the two integrals coincide. A natural question, raised by several authors (see e.g. [10, 2], and [8, Conjecture 9]), is whether the Minkowski inequality holds for *every* mean-convex domain. As an immediate consequence of Theorem 1.1, we can answer it in the affirmative, including the characterisation of the equality case.

**Corollary 1.2** (Minkowski Inequality for Mean-Convex Domains)**.** *Let $\Omega \subset \mathbb{R}^3$ be a nonempty bounded open set with smooth mean-convex boundary, i.e. $\mathrm{H} \geq 0$ on $\partial\Omega$. Then*

$$\Big(\int_{\partial\Omega} \mathrm{H}\,\mathrm{d}\sigma\Big)^2 \;\geq\; 16\pi\,|\partial\Omega|, \tag{1.4}$$

*and equality holds if and only if $\Omega$ is a round ball.*

The proof of Theorem 1.1 is based on a comparison between $\overline{\Omega}$ and two of its hulls: the convex hull $\Omega^{\mathrm{co}} := \operatorname{conv}\overline{\Omega}$ and the *mean-convex hull* $\Omega^{\mathrm{mc}}$ introduced by Spadaro [32] and further studied in [33]. Loosely speaking, $\Omega^{\mathrm{mc}}$ is the smallest closed set containing $\overline{\Omega}$ which is a barrier for minimal surfaces, in the sense that every minimal surface whose edge lies in $\Omega^{\mathrm{mc}}$ is entirely contained in $\Omega^{\mathrm{mc}}$. Since closed convex sets are barriers, the three sets are nested, $\overline{\Omega} \subset \Omega^{\mathrm{mc}} \subset \Omega^{\mathrm{co}}$. To compare them, we introduce the *deficit*

$$\mathcal{D}(E) \;:=\; \Big(\int_{\partial E} |\mathrm{H}|\,\mathrm{d}\sigma\Big)^2 - 16\pi\,|\partial E|, \tag{1.5}$$

which is homogeneous of degree two under dilations and vanishes on round balls. For the sets $\Omega^{\mathrm{mc}}$ and $\Omega^{\mathrm{co}}$, which are mean-convex and convex respectively, it coincides with the Minkowski deficit, since the mean curvature is nonnegative. The inequality (1.3) then turns out to be the end point of the following monotonicity.

**Theorem 1.3** (Monotonicity of the Deficit)**.** *Let $\Omega \subset \mathbb{R}^3$ be a bounded connected open set with smooth boundary. Then*

$$\mathcal{D}(\Omega) \ \geq\ \mathcal{D}(\Omega^{\mathrm{mc}}) \ \geq\ \mathcal{D}(\Omega^{\mathrm{co}}) \ \geq\ 0, \tag{1.6}$$

*where $\mathcal{D}$ is the deficit defined in (1.5), and $\Omega^{\mathrm{mc}}$ and $\Omega^{\mathrm{co}}$ are the mean-convex hull and the convex hull of $\overline{\Omega}$, respectively.*

The last inequality is Minkowski's. The second one is comparatively soft: passing from $\Omega^{\mathrm{mc}}$ to $\Omega^{\mathrm{co}}$ decreases the area, because $\Omega^{\mathrm{mc}}$ turns out to be outward minimising, and it also decreases the total mean curvature, by a recent integral-geometric result of Topping [34]. The heart of the matter is the first inequality. Filling in $\Omega$ to obtain $\Omega^{\mathrm{mc}}$ removes some total mean curvature, but it may also remove some area, and the decrease in total absolute mean curvature is opposed, in the deficit, by any decrease in area. The two effects are compared through the following identity. Here and throughout the paper, $R_\Omega$ and $c_\Omega$ denote the circumradius and the circumcentre of $\overline{\Omega}$, i.e. the radius and the centre of the smallest closed ball containing $\overline{\Omega}$.

**Theorem 1.4** (Deficit Identity)**.** *Let $\Omega \subset \mathbb{R}^3$ be a bounded open set with smooth boundary. Then*

$$\begin{aligned}
\mathcal{D}(\Omega) - \mathcal{D}(\Omega^{\mathrm{mc}}) \ &= \Big( \int_{\partial\Omega} |\mathrm{H}|\, \mathrm{d}\sigma - \int_{\partial\Omega^{\mathrm{mc}}} |\mathrm{H}|\, \mathrm{d}\sigma \Big) \Big( \int_{\partial\Omega} |\mathrm{H}|\, \mathrm{d}\sigma + \int_{\partial\Omega^{\mathrm{mc}}} |\mathrm{H}|\, \mathrm{d}\sigma - 8\pi R_\Omega \Big) \\
&\quad + \ 8\pi \int_{\partial\Omega \setminus \partial\Omega^{\mathrm{mc}}} \big( R_\Omega\, |\mathrm{H}| - \mathrm{H}\, \langle x - c_\Omega \,|\, \nu \rangle \big)\, \mathrm{d}\sigma,
\end{aligned} \tag{1.7}$$

*where $\mathcal{D}$ is the deficit defined in (1.5), $\Omega^{\mathrm{mc}}$ is the mean-convex hull of $\overline{\Omega}$, $R_\Omega$ and $c_\Omega$ are the circumradius and the circumcentre of $\overline{\Omega}$, and $\nu$ is the exterior unit normal to $\partial\Omega$.*

Let us briefly explain why each term on the right-hand side of (1.7) is nonnegative. The boundary of $\Omega^{\mathrm{mc}}$ consists of a portion of $\partial\Omega$ and of a minimal surface, and it is mean-convex. Hence the total mean curvature of $\partial\Omega^{\mathrm{mc}}$ is just the integral of $\mathrm{H}$ over the contact set $\partial\Omega \cap \partial\Omega^{\mathrm{mc}}$, where $\mathrm{H} \geq 0$. In particular, the first factor equals the integral of $|\mathrm{H}|$ over $\partial\Omega \setminus \partial\Omega^{\mathrm{mc}}$, and it is nonnegative. The last integrand is nonnegative too, because $\overline{\Omega}$ lies in the ball of radius $R_\Omega$ centred at $c_\Omega$, so that $|\langle x - c_\Omega \,|\, \nu \rangle| \leq R_\Omega$ on $\partial\Omega$. The second factor is the most interesting one. By Topping's result, the total mean curvature of $\partial\Omega^{\mathrm{mc}}$ is at least that of the convex hull, and we show that the latter is at least $4\pi R_\Omega$. This bound, which is optimal for convex bodies degenerating to a segment, is the only place where the size of $\Omega$ enters the argument.

Adding to (1.7) the elementary identity describing the passage from $\Omega^{\mathrm{mc}}$ to $\Omega^{\mathrm{co}}$, one obtains a decomposition of the difference between the deficits of $\Omega$ and of its convex hull into a sum of terms, each of which is nonnegative. This decomposition contains at once the inequality (1.3), the monotonicity (1.6) and, as we shall see, the rigidity statement.

**Corollary 1.5** (Deficit Decomposition)**.** *Let $\Omega \subset \mathbb{R}^3$ be a bounded open set with smooth boundary. Then*

$$\begin{aligned}
\mathcal{D}(\Omega) - \mathcal{D}(\Omega^{\mathrm{co}}) \ &= \Big( \int_{\partial\Omega} |\mathrm{H}|\, \mathrm{d}\sigma - \int_{\partial\Omega^{\mathrm{mc}}} |\mathrm{H}|\, \mathrm{d}\sigma \Big) \Big( \int_{\partial\Omega} |\mathrm{H}|\, \mathrm{d}\sigma + \int_{\partial\Omega^{\mathrm{mc}}} |\mathrm{H}|\, \mathrm{d}\sigma - 8\pi R_\Omega \Big) \\
&\quad + \ 8\pi \int_{\partial\Omega \setminus \partial\Omega^{\mathrm{mc}}} \big( R_\Omega\, |\mathrm{H}| - \mathrm{H}\, \langle x - c_\Omega \,|\, \nu \rangle \big)\, \mathrm{d}\sigma \\
&\quad + \ \Big( \int_{\partial\Omega^{\mathrm{mc}}} |\mathrm{H}|\, \mathrm{d}\sigma - \int_{\partial\Omega^{\mathrm{co}}} |\mathrm{H}|\, \mathrm{d}\sigma \Big) \Big( \int_{\partial\Omega^{\mathrm{mc}}} |\mathrm{H}|\, \mathrm{d}\sigma + \int_{\partial\Omega^{\mathrm{co}}} |\mathrm{H}|\, \mathrm{d}\sigma \Big) \\
&\quad + \ 16\pi \,\big( |\partial\Omega^{\mathrm{co}}| - |\partial\Omega^{\mathrm{mc}}| \big),
\end{aligned} \tag{1.8}$$

*where $\mathcal{D}$ is the deficit defined in (1.5), $\Omega^{\mathrm{mc}}$ and $\Omega^{\mathrm{co}}$ are the mean-convex hull and the convex hull of $\overline{\Omega}$, respectively, $R_\Omega$ and $c_\Omega$ are the circumradius and the circumcentre of $\overline{\Omega}$, and $\nu$ is the exterior unit normal to $\partial\Omega$. If $\Omega$ is connected, each of the four terms on the right-hand side is nonnegative, and so is $\mathcal{D}(\Omega^{\mathrm{co}})$.*

It is worth pointing out that the identity (1.7) is not specific to the mean-convex hull: it only uses the facts that $\partial\Omega^{\mathrm{mc}}$ is made of a portion of $\partial\Omega$ and of a minimal surface, that it is mean-convex, and that the area of a closed surface can be computed through the Minkowski formula $2|\partial E| = \int_{\partial E} \mathrm{H}\langle x - c \,|\, \nu\rangle \,\mathrm{d}\sigma$. What makes the mean-convex hull special is the absence of holes in its plane sections, which is the key to Topping's comparison and which is not shared, for instance, by the strictly outward minimising hull.

Let us also comment on the role of the dimension. The argument is genuinely three-dimensional, and several of its ingredients do not have a direct counterpart in $\mathbb{R}^n$, $n \geq 4$, where the analogue of (1.3) would read

$$\int_{\partial\Omega} |\mathrm{H}| \,\mathrm{d}\sigma \;\geq\; (n-1)\, |\mathbb{S}^{n-1}|^{\frac{1}{n-1}} \, |\partial\Omega|^{\frac{n-2}{n-1}}.$$

First, in $\mathbb{R}^n$ the total mean curvature of a convex body is proportional to its intrinsic volume of order $n-2$, and not to its mean width, which is instead related to the integral of the $(n-2)$-th elementary symmetric function of the principal curvatures. Accordingly, the Crofton formula expresses the total mean curvature as an average of Euler characteristics of sections by affine 2*-planes*, which are hyperplanes only when $n = 3$. On the other hand, the barrier property of the mean-convex hull concerns minimal hypersurfaces: it implies that sections by hyperplanes have no holes, but it gives no information on sections by 2-planes when $n \geq 4$, since a flat 2-disc is not a hypersurface. Hence Topping's comparison would need a substantially different formulation. Second, and more quantitatively, the circumradius estimate has no counterpart in higher dimensions. The lower bound of the mean width in terms of the circumradius is valid in every dimension [23, 5], but for $n \geq 4$ the mean width is no longer the total mean curvature, and no estimate of the form $\int_{\partial C} \mathrm{H} \,\mathrm{d}\sigma \geq c_n R(C)^{n-2}$, with $c_n > 0$, can hold for all convex bodies $C \subset \mathbb{R}^n$ with circumradius $R(C)$. Indeed, the convex bodies $C_\varepsilon = [-1, 1]e_1 + \varepsilon B^n$ have circumradius $1 + \varepsilon$, whereas their intrinsic volume of order $n-2$, and hence their total mean curvature, tends to that of the segment $[-1, 1]e_1$, which vanishes when $n \geq 4$. The exponents $n-1$ and $n-2$ of the higher dimensional inequality are less of an obstacle: setting $q = (n-1)/(n-2) > 1$, the difference of the $q$-th powers of two total mean curvatures can still be bounded from below by the convexity of $t \mapsto t^q$, but the resulting coefficient would have to be controlled geometrically in terms of the circumradius, which is precisely what fails. Finally, the regularity of the mean-convex hull is not the issue for $4 \leq n \leq 7$, since the $C^{1,1}$ regularity theory of Spadaro holds up to dimension seven, with partial regularity in higher dimensions [33, Theorem 0.1 and Corollary 0.2]: in this range, the obstacles described above are of geometric nature. Whether the sharp total mean curvature inequality, or at least the Minkowski inequality for mean-convex domains, holds in $\mathbb{R}^n$, $n \geq 4$, remains an open question.

1.1. **Summary.** In Section 2 we state the main ingredients of the proof, namely the structure of the mean-convex hull, a balance formula for the areas of $\partial\Omega$ and $\partial\Omega^{\mathrm{mc}}$, Topping's comparison between the two hulls, and the circumradius estimate, and we use them to prove Theorems 1.4, 1.3 and 1.1, including the rigidity statement, as well as Corollaries 1.2 and 1.5. The ingredients are then proved one by one in the following sections: the mean-convex hull is discussed in Section 3, the balance formula in Section 4, Topping's comparison in Section 5 and the circumradius estimate in Section 6. The material of Sections 3 and 5 is essentially due to Spadaro and Topping, and it is included for the reader's convenience.

1.2. **Notation and conventions.** By a *bounded open set with smooth boundary* we always mean a nonempty bounded open set $\Omega \subset \mathbb{R}^3$ whose boundary is a smooth embedded surface, with $\Omega$ lying locally on one side of $\partial\Omega$. Since $\partial\Omega$ is compact, it has finitely many connected components; hence $\Omega$ has finitely many connected components, each of which is again a bounded open set with smooth boundary, and the boundaries of distinct components are disjoint. We denote by $\nu$ the exterior unit normal, by $h(X, Y) = \langle D_X \nu \,|\, Y\rangle$ the second fundamental form, by $\kappa_1, \kappa_2$ the principal curvatures and by $\mathrm{H} = \kappa_1 + \kappa_2$ the mean curvature, so that convex sets have $h \geq 0$ and a sphere of radius $r$ has $\mathrm{H} = 2/r$. The area measure on a surface is denoted by $\sigma$. Besides smooth domains, we shall deal with compact sets $E$ whose boundary is an embedded surface of class $C^{1,1}$: in this case $\nu$ is Lipschitz, and $h$ and $\mathrm{H}$ are bounded functions defined almost everywhere on $\partial E$. The *width* of a compact set $X$ in the direction $\theta \in \mathbb{S}^2$ is

$$w_X(\theta) \;:=\; \max_{x \in X} \langle x \,|\, \theta \rangle \;-\; \min_{x \in X} \langle x \,|\, \theta \rangle,$$

and we observe that $w_X = w_{\operatorname{conv} X}$. For a convex body $C$, i.e. a compact convex set with non-empty interior, we define the total mean curvature of $\partial C$ through Cauchy's formula

$$\int_{\partial C} |\mathrm{H}| \, \mathrm{d}\sigma \;=\; \int_{\partial C} \mathrm{H} \, \mathrm{d}\sigma \;:=\; \int_{\mathbb{S}^2} w_C(\theta) \, \mathrm{d}\sigma(\theta). \tag{1.9}$$

The boundary of a convex body may have edges and corners, so that its mean curvature need not be defined as a function. Nevertheless, the notation in (1.9) is consistent: the right-hand side agrees with the integral of the mean curvature whenever $\partial C$ is of class $C^{1,1}$ (Remark 5.2), and it is the quantity appearing in the Minkowski inequality for general convex bodies. With the normalisation of [29], it equals $2\pi V_1(C)$, where $V_1$ is the first intrinsic volume.

## 2. Proof of the main results

In this section we state the main ingredients of the proof and we derive from them Theorems 1.4, 1.3 and 1.1, as well as Corollaries 1.2 and 1.5. The proofs of the ingredients are postponed to Sections 3–6. Throughout the section, $\Omega \subset \mathbb{R}^3$ is a bounded open set with smooth boundary.

### 2.1. Main ingredients.

The central object of our analysis is the mean-convex hull introduced by Spadaro [32], in the form used by Topping [34].

**Definition 2.1** (Global Barriers and Mean-Convex Hull)**.** *A closed set $\Theta \subset \mathbb{R}^3$ is a* global barrier *for minimal surfaces if every bounded, connected, smoothly embedded minimal surface $\Sigma$ without boundary and with finite area, whose* edge $\overline{\Sigma} \setminus \Sigma$ *lies in $\Theta$, is entirely contained in $\Theta$. The* mean-convex hull *of a set $F \subset \mathbb{R}^3$ is the intersection $F^{\mathrm{mc}}$ of all the global barriers containing $F$. For a bounded open set $\Omega \subset \mathbb{R}^3$, we write $\Omega^{\mathrm{mc}}$ for the mean-convex hull of $\overline{\Omega}$.*

Since an intersection of global barriers is a global barrier, $\Omega^{\mathrm{mc}}$ is the smallest global barrier containing $\overline{\Omega}$. Closed convex sets are global barriers, by the convex hull property of minimal surfaces, whereas a solid torus is not, since it contains circles spanning flat discs which leave it. The structure of $\Omega^{\mathrm{mc}}$ is described by the following theorem, whose regularity part is due to Spadaro [32, Theorem 0.1], [33, Theorem 0.1 and Corollary 0.2], see also [34, Theorem 2.4 and Remark 2.5], and which is illustrated in Figure 1.

**Theorem 2.2** (Structure of the Mean-Convex Hull)**.** *Let $\Omega \subset \mathbb{R}^3$ be a bounded open set with smooth boundary. Then the mean-convex hull $\Omega^{\mathrm{mc}}$ of $\overline{\Omega}$ is a compact set with boundary of class $C^{1,1}$, and the following properties hold, where $\Omega^{\mathrm{co}}$ is the convex hull of $\overline{\Omega}$.*

(i) $\overline{\Omega} \subset \Omega^{\mathrm{mc}} \subset \Omega^{\mathrm{co}}$.

(ii) *$\partial\Omega^{\mathrm{mc}} \setminus \partial\Omega$ is a smooth minimal surface.*

(iii) *On the contact set $\partial\Omega \cap \partial\Omega^{\mathrm{mc}}$, the exterior normals of $\partial\Omega$ and $\partial\Omega^{\mathrm{mc}}$ coincide everywhere, and their mean curvatures coincide almost everywhere with respect to the standard surface measure.*

(iv) *$\Omega^{\mathrm{mc}}$ is strictly outward minimising, i.e. $|\partial\Omega^{\mathrm{mc}}| \leq \mathrm{P}(F)$ for every bounded set $F \supset \Omega^{\mathrm{mc}}$ of finite perimeter, with equality only if $F$ coincides with $\Omega^{\mathrm{mc}}$ up to a negligible set. In particular, $|\partial\Omega^{\mathrm{mc}}| \leq |\partial\Omega^{\mathrm{co}}|$, with equality if and only if $\Omega^{\mathrm{mc}} = \Omega^{\mathrm{co}}$.*

(v) *$\partial\Omega^{\mathrm{mc}}$ is mean-convex, i.e. its mean curvature is nonnegative almost everywhere with respect to the standard surface measure. In particular, by (iii), the mean curvature of $\partial\Omega$ is nonnegative almost everywhere on the contact set $\partial\Omega \cap \partial\Omega^{\mathrm{mc}}$.*

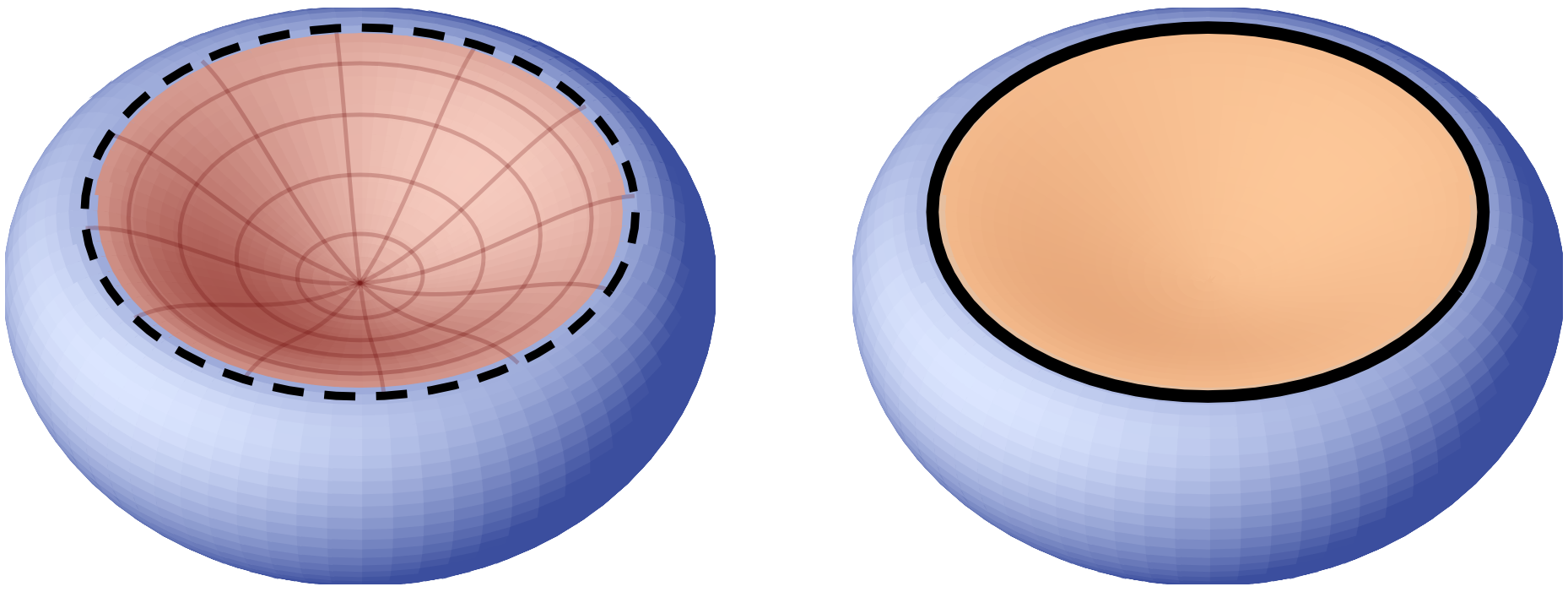

(a) $\Omega$

(b) $\Omega^{\mathrm{mc}}$

Figure 1. (a) A domain $\Omega$ of revolution with a notch on its top. (b) Its mean-convex hull $\Omega^{\mathrm{mc}}$. The boundary of $\Omega^{\mathrm{mc}}$ consists of the contact set $\partial\Omega \cap \partial\Omega^{\mathrm{mc}}$ (blue) and of the minimal surface $\partial\Omega^{\mathrm{mc}} \setminus \partial\Omega$, here a flat disc (orange), which meets $\partial\Omega$ tangentially along a circle (dashed in (a), solid in (b)). The portion $\partial\Omega \setminus \partial\Omega^{\mathrm{mc}}$ (red) is the boundary of the notch, which is filled in by the hull.

Items (ii) and (iii) say that, as far as the total mean curvature and the area are concerned, $\Omega$ and $\Omega^{\mathrm{mc}}$ only differ on $\partial\Omega \setminus \partial\Omega^{\mathrm{mc}}$. For the total mean curvature this is immediate, since the minimal part of $\partial\Omega^{\mathrm{mc}}$ gives no contribution. For the area, it becomes visible as soon as the area is written through the Minkowski formula, and it leads to the following balance formula.

**Proposition 2.3** (Balance Formula)**.** *Let $\Omega \subset \mathbb{R}^3$ be a bounded open set with smooth boundary. Then*

$$\int_{\partial\Omega^{\mathrm{mc}}} \mathrm{H}\, \mathrm{d}\sigma = \int_{\partial\Omega \cap \partial\Omega^{\mathrm{mc}}} \mathrm{H}\, \mathrm{d}\sigma, \tag{2.1}$$

*and, for every $c \in \mathbb{R}^3$,*

$$|\partial\Omega| - |\partial\Omega^{\mathrm{mc}}| = \frac{1}{2} \int_{\partial\Omega \setminus \partial\Omega^{\mathrm{mc}}} \mathrm{H}\, \langle x - c \,|\, \nu \rangle\, \mathrm{d}\sigma, \tag{2.2}$$

*where $\Omega^{\mathrm{mc}}$ is the mean-convex hull of $\overline{\Omega}$ and $\nu$ is the exterior unit normal to $\partial\Omega$.*

The comparison between the total mean curvatures of the two hulls is due to Topping. It relies on a Crofton formula, which expresses the total mean curvature as an average of Euler characteristics of plane sections, combined with the fact that, by the barrier property, the plane sections of $\Omega^{\mathrm{mc}}$ have no holes. This is the only point where the connectedness of $\Omega$ is needed: for instance, if $\Omega$ is the union of two unit balls whose centres are at distance $L > 4$, the total mean curvature of $\partial\Omega^{\mathrm{mc}}$ is at most $16\pi$, by (2.1), while that of the convex hull is $2\pi L + 8\pi$.

**Theorem 2.4** (Comparison of Total Mean Curvatures, [34, proof of Theorem 1.4])**.** *Let $\Omega \subset \mathbb{R}^3$ be a bounded connected open set with smooth boundary. Then*

$$\int_{\partial\Omega^{\mathrm{mc}}} \mathrm{H}\, \mathrm{d}\sigma \ \geq \ \int_{\partial\Omega^{\mathrm{co}}} \mathrm{H}\, \mathrm{d}\sigma,$$

*where $\Omega^{\mathrm{mc}}$ and $\Omega^{\mathrm{co}}$ are the mean-convex hull and the convex hull of $\overline{\Omega}$, respectively, and the total mean curvature of $\Omega^{\mathrm{co}}$ is defined through Cauchy's formula* (1.9)*.*

The total mean curvature of the convex hull, in turn, controls the circumradius from above. Since by (1.9) the total mean curvature of a convex body is $4\pi$ times its mean width, this is a classical estimate due to Linhart [23]; see [5, Theorem 1.4(i)] for the general statement, including the characterisation of the extremal case. The constant $4\pi$ is optimal, in the sense that equality is approached by convex bodies degenerating to a segment.

**Proposition 2.5** (Circumradius Estimate)**.** *Let $\Omega \subset \mathbb{R}^3$ be a bounded open set. Then*

$$\int_{\partial\Omega^{\mathrm{co}}} \mathrm{H}\,\mathrm{d}\sigma \;\geq\; 4\pi R_\Omega,$$

*where $\Omega^{\mathrm{co}}$ is the convex hull of $\overline{\Omega}$, whose total mean curvature is defined through Cauchy's formula* (1.9)*, and $R_\Omega$ is the circumradius of $\overline{\Omega}$.*

Finally, we shall make use of the classical Minkowski inequality for convex bodies, including the characterisation of the equality case, which is needed for the rigidity statement. Recall that, by (1.9), for a convex body the deficit $\mathcal{D}$ is the usual Minkowski deficit. Since we apply it to the convex hull $\Omega^{\mathrm{co}}$, whose boundary need not be smooth, we need it for general convex bodies. In the language of mixed volumes, if $B$ denotes the unit ball, the total mean curvature and the area of a convex body $C$ are given by $\int_{\partial C} \mathrm{H}\,\mathrm{d}\sigma = 6\,V(C,B,B)$ and $|\partial C| = 3\,V(C,C,B)$, while $V(B,B,B) = 4\pi/3$. Hence

$$\mathcal{D}(C) = 36\,\big(V(C,B,B)^2 - V(C,C,B)\,V(B,B,B)\big),$$

and the Minkowski inequality is the special case $K = C$, $L = M = B$ of Minkowski's quadratic inequality $V(K,L,M)^2 \geq V(K,K,M)\,V(L,L,M)$ for convex bodies in $\mathbb{R}^3$ [26], see also [4] and [29, Chapter 7]. When the reference body $M$ is smooth, equality in the quadratic inequality holds only if $K$ and $L$ are homothetic: this is due to Hilbert [18] for sufficiently smooth $M$, and to Schneider [30] for general smooth convex bodies $M$; see also [31], where the extremals are characterised for arbitrary $M$. We only need the case $L = M = B$, which says that equality in Minkowski's inequality holds only for balls; see [29, Theorem 7.6.17] and [31, Theorem 2.2 and Section 2.2].

**Theorem 2.6** (Minkowski Inequality for Convex Bodies, [26])**.** *Let $C \subset \mathbb{R}^3$ be a convex body with non-empty interior. Then $\mathcal{D}(C) \geq 0$, and equality holds if and only if $C$ is a ball.*

2.2. **Proof of the main results.** We start with the deficit identity, which is an algebraic consequence of the balance formula and of the mean convexity of $\partial\Omega^{\mathrm{mc}}$.

*Proof of Theorem 1.4.* By Theorem 2.2(v), the mean curvature of $\partial\Omega^{\mathrm{mc}}$ is nonnegative, so that $|\mathrm{H}| = \mathrm{H}$ on $\partial\Omega^{\mathrm{mc}}$ and, by (iii), on the contact set $\partial\Omega \cap \partial\Omega^{\mathrm{mc}}$, up to negligible sets. Hence (2.1) gives

$$\int_{\partial\Omega} |\mathrm{H}|\,\mathrm{d}\sigma - \int_{\partial\Omega^{\mathrm{mc}}} |\mathrm{H}|\,\mathrm{d}\sigma = \int_{\partial\Omega} |\mathrm{H}|\,\mathrm{d}\sigma - \int_{\partial\Omega\cap\partial\Omega^{\mathrm{mc}}} |\mathrm{H}|\,\mathrm{d}\sigma = \int_{\partial\Omega\setminus\partial\Omega^{\mathrm{mc}}} |\mathrm{H}|\,\mathrm{d}\sigma.$$

Combining this with (2.2) for $c = c_\Omega$, we get

$$\begin{aligned}
\mathcal{D}(\Omega) - \mathcal{D}(\Omega^{\mathrm{mc}}) &= \Big(\int_{\partial\Omega} |\mathrm{H}|\,\mathrm{d}\sigma - \int_{\partial\Omega^{\mathrm{mc}}} |\mathrm{H}|\,\mathrm{d}\sigma\Big)\Big(\int_{\partial\Omega} |\mathrm{H}|\,\mathrm{d}\sigma + \int_{\partial\Omega^{\mathrm{mc}}} |\mathrm{H}|\,\mathrm{d}\sigma\Big) \\
&\qquad - 16\pi\big(|\partial\Omega| - |\partial\Omega^{\mathrm{mc}}|\big) \\
&= \Big(\int_{\partial\Omega} |\mathrm{H}|\,\mathrm{d}\sigma - \int_{\partial\Omega^{\mathrm{mc}}} |\mathrm{H}|\,\mathrm{d}\sigma\Big)\Big(\int_{\partial\Omega} |\mathrm{H}|\,\mathrm{d}\sigma + \int_{\partial\Omega^{\mathrm{mc}}} |\mathrm{H}|\,\mathrm{d}\sigma\Big) \\
&\qquad - 8\pi R_\Omega \int_{\partial\Omega\setminus\partial\Omega^{\mathrm{mc}}} |\mathrm{H}|\,\mathrm{d}\sigma + 8\pi \int_{\partial\Omega\setminus\partial\Omega^{\mathrm{mc}}} \big(R_\Omega\,|\mathrm{H}| - \mathrm{H}\,\langle x - c_\Omega \,|\, \nu\rangle\big)\,\mathrm{d}\sigma.
\end{aligned}$$

Writing again the integral of $|\mathrm{H}|$ over $\partial\Omega\setminus\partial\Omega^{\mathrm{mc}}$ as the difference of the total mean curvatures of $\partial\Omega$ and $\partial\Omega^{\mathrm{mc}}$, we obtain (1.7). □

The deficit decomposition follows by adding to (1.7) the identity describing the passage from $\Omega^{\mathrm{mc}}$ to $\Omega^{\mathrm{co}}$.

*Proof of Corollary 1.5.* By the very definition (1.5) of the deficit,

$$\begin{aligned} \mathcal{D}(\Omega^{\mathrm{mc}}) - \mathcal{D}(\Omega^{\mathrm{co}}) = {} & \Big( \int_{\partial\Omega^{\mathrm{mc}}} |\mathrm{H}| \, \mathrm{d}\sigma - \int_{\partial\Omega^{\mathrm{co}}} |\mathrm{H}| \, \mathrm{d}\sigma \Big) \Big( \int_{\partial\Omega^{\mathrm{mc}}} |\mathrm{H}| \, \mathrm{d}\sigma + \int_{\partial\Omega^{\mathrm{co}}} |\mathrm{H}| \, \mathrm{d}\sigma \Big) \\ & + 16\pi \big( |\partial\Omega^{\mathrm{co}}| - |\partial\Omega^{\mathrm{mc}}| \big). \end{aligned}$$

Adding this identity to (1.7) gives (1.8). The nonnegativity of the four terms on the right-hand side, as well as that of $\mathcal{D}(\Omega^{\mathrm{co}})$, when $\Omega$ is connected, is established in the proof of Theorem 1.3 below. $\square$

We now prove the monotonicity of the deficit, going through the chain (1.6) from right to left.

*Proof of Theorem 1.3.* The convex hull $\Omega^{\mathrm{co}}$ has non-empty interior, so that $\mathcal{D}(\Omega^{\mathrm{co}}) \geq 0$ by Theorem 2.6. Next, the total mean curvature of $\partial\Omega^{\mathrm{co}}$ is nonnegative by (1.9), and it does not exceed that of $\partial\Omega^{\mathrm{mc}}$ by Theorem 2.4, where we recall that $|\mathrm{H}| = \mathrm{H}$ on $\partial\Omega^{\mathrm{mc}}$ by Theorem 2.2(v). On the other hand, $|\partial\Omega^{\mathrm{mc}}| \leq |\partial\Omega^{\mathrm{co}}|$ by Theorem 2.2(iv). Therefore

$$\mathcal{D}(\Omega^{\mathrm{mc}}) = \Big( \int_{\partial\Omega^{\mathrm{mc}}} |\mathrm{H}| \, \mathrm{d}\sigma \Big)^2 - 16\pi |\partial\Omega^{\mathrm{mc}}| \; \geq \; \Big( \int_{\partial\Omega^{\mathrm{co}}} |\mathrm{H}| \, \mathrm{d}\sigma \Big)^2 - 16\pi |\partial\Omega^{\mathrm{co}}| = \mathcal{D}(\Omega^{\mathrm{co}}).$$

To prove that $\mathcal{D}(\Omega) \geq \mathcal{D}(\Omega^{\mathrm{mc}})$, we show that both terms on the right-hand side of (1.7) are nonnegative. As observed in the proof of Theorem 1.4,

$$\int_{\partial\Omega} |\mathrm{H}| \, \mathrm{d}\sigma - \int_{\partial\Omega^{\mathrm{mc}}} |\mathrm{H}| \, \mathrm{d}\sigma = \int_{\partial\Omega \setminus \partial\Omega^{\mathrm{mc}}} |\mathrm{H}| \, \mathrm{d}\sigma \; \geq \; 0.$$

Combining this with Theorem 2.4 and Proposition 2.5, we also get

$$\int_{\partial\Omega} |\mathrm{H}| \, \mathrm{d}\sigma + \int_{\partial\Omega^{\mathrm{mc}}} |\mathrm{H}| \, \mathrm{d}\sigma - 8\pi R_\Omega \; \geq \; 2 \Big( \int_{\partial\Omega^{\mathrm{mc}}} |\mathrm{H}| \, \mathrm{d}\sigma - 4\pi R_\Omega \Big) \; \geq \; 2 \Big( \int_{\partial\Omega^{\mathrm{co}}} |\mathrm{H}| \, \mathrm{d}\sigma - 4\pi R_\Omega \Big) \; \geq \; 0.$$

As for the last integral in (1.7), every $x \in \partial\Omega$ lies in the closed ball of radius $R_\Omega$ centred at $c_\Omega$, so that $|\langle x - c_\Omega \,|\, \nu \rangle| \leq |x - c_\Omega| \leq R_\Omega$, and therefore $R_\Omega |\mathrm{H}| - \mathrm{H} \langle x - c_\Omega \,|\, \nu \rangle \geq 0$. This proves that $\mathcal{D}(\Omega) \geq \mathcal{D}(\Omega^{\mathrm{mc}})$, and completes the proof. Note that we have shown, along the way, that each of the four terms on the right-hand side of (1.8) is nonnegative, as well as $\mathcal{D}(\Omega^{\mathrm{co}})$. $\square$

The sharp total mean curvature inequality for possibly disconnected domains follows from Theorem 1.3 by superadditivity. As for the rigidity statement, in the equality case both $\mathcal{D}(\Omega^{\mathrm{co}})$ and all the terms in the deficit decomposition (1.8) must vanish. The vanishing of $\mathcal{D}(\Omega^{\mathrm{co}})$, combined with the equality case in Theorem 2.6, says that $\Omega^{\mathrm{co}}$ is a ball; the vanishing of the area term, combined with the strict outward minimality of $\Omega^{\mathrm{mc}}$, says that $\Omega^{\mathrm{mc}}$ is the same ball; finally, the vanishing of the first term in (1.8), whose second factor is then positive, forces the mean curvature to vanish on the part of $\partial\Omega$ which is not touched by the hull, and by the balance formula this part has zero area, hence it is empty.

*Proof of Theorem 1.1.* Let $\Omega_1, \ldots, \Omega_N$ be the connected components of $\Omega$. As observed in Section 1.2, each of them is a bounded open set with smooth boundary, and their boundaries are pairwise disjoint, so that $\partial\Omega$ is the disjoint union of $\partial\Omega_1, \ldots, \partial\Omega_N$. Theorem 1.3 gives

$$\Big( \int_{\partial\Omega_i} |\mathrm{H}| \, \mathrm{d}\sigma \Big)^2 \; \geq \; 16\pi \, |\partial\Omega_i| \; > \; 0 \qquad \text{for every } i = 1, \ldots, N.$$

In particular, all the total mean curvatures of the components are positive, and

$$\Big( \sum_{i=1}^{N} \int_{\partial\Omega_i} |\mathrm{H}| \, \mathrm{d}\sigma \Big)^2 \; \geq \; \sum_{i=1}^{N} \Big( \int_{\partial\Omega_i} |\mathrm{H}| \, \mathrm{d}\sigma \Big)^2 \; \geq \; 16\pi \sum_{i=1}^{N} |\partial\Omega_i| = 16\pi |\partial\Omega|. \tag{2.3}$$

This proves (1.3).

Assume now that equality holds in (1.3). Since the total mean curvatures of the components are positive, the first inequality in (2.3) is strict as soon as $N \geq 2$, hence $\Omega$ is connected. Then $\mathcal{D}(\Omega) = 0$, so that, by (1.8), $\mathcal{D}(\Omega^{\mathrm{co}})$ equals minus the sum of the four terms on the right-hand side. Since all these quantities are nonnegative, $\mathcal{D}(\Omega^{\mathrm{co}})$ and the four terms must all vanish.

First, $\mathcal{D}(\Omega^{\mathrm{co}}) = 0$ and, by Theorem 2.6, $\Omega^{\mathrm{co}}$ is a closed ball $\overline{B_r(p)}$. Every extreme point of the convex hull of a compact set belongs to the set itself, hence the whole sphere $\partial B_r(p)$ is contained in $\overline{\Omega}$. In particular, $\overline{B_r(p)}$ is also the smallest closed ball containing $\overline{\Omega}$, that is, $R_\Omega = r$ and $c_\Omega = p$. Moreover, since $\Omega$ is open and contained in $\overline{B_r(p)}$, it is contained in $B_r(p)$, and therefore $\partial B_r(p) \subset \partial\Omega$. Being a closed connected surface, $\partial B_r(p)$ is a connected component of $\partial\Omega$.

Second, $|\partial\Omega^{\mathrm{mc}}| = |\partial\Omega^{\mathrm{co}}|$, so that $\Omega^{\mathrm{mc}} = \Omega^{\mathrm{co}} = \overline{B_r(p)}$ by Theorem 2.2(iv). Hence $\partial\Omega^{\mathrm{mc}} = \partial B_r(p)$, and $\partial\Omega \setminus \partial\Omega^{\mathrm{mc}}$ is the union of the connected components of $\partial\Omega$ other than $\partial B_r(p)$.

Third, the total mean curvature of $\partial\Omega^{\mathrm{mc}} = \partial B_r(p)$ is $8\pi r$, and $R_\Omega = r$, so that the second factor in the first term on the right-hand side of (1.8) satisfies

$$\int_{\partial\Omega} |\mathrm{H}|\,\mathrm{d}\sigma + \int_{\partial\Omega^{\mathrm{mc}}} |\mathrm{H}|\,\mathrm{d}\sigma - 8\pi R_\Omega \;=\; \int_{\partial\Omega} |\mathrm{H}|\,\mathrm{d}\sigma \;\geq\; \int_{\partial B_r(p)} |\mathrm{H}|\,\mathrm{d}\sigma \;=\; 8\pi r \;>\; 0,$$

where we used that $\partial B_r(p) \subset \partial\Omega$. Since the first term vanishes, its first factor must vanish, i.e. $\int_{\partial\Omega\setminus\partial\Omega^{\mathrm{mc}}} |\mathrm{H}|\,\mathrm{d}\sigma = 0$. Thus $\mathrm{H} = 0$ on $\partial\Omega \setminus \partial\Omega^{\mathrm{mc}}$, and the balance formula (2.2) gives $|\partial\Omega| = |\partial\Omega^{\mathrm{mc}}| = |\partial B_r(p)|$. Since any connected component of $\partial\Omega$ other than $\partial B_r(p)$ would have positive area, we conclude that $\partial\Omega = \partial B_r(p)$, and therefore $\Omega = B_r(p)$. □

*Proof of Corollary 1.2.* If $\partial\Omega$ is mean-convex, then $|\mathrm{H}| = \mathrm{H}$ on $\partial\Omega$, and (1.4), together with the characterisation of the equality case, is a special case of Theorem 1.1. □

## 3. The mean-convex hull

In this section we prove Theorem 2.2. Its content is essentially due to Spadaro [32, 33] and Topping [34]. The mean-convex hull was introduced in the unpublished manuscript [32], whose main result is the $C^{1,1}$ regularity of the hull in $\mathbb{R}^n$, $n \leq 7$, together with the minimality of its free boundary [32, Theorem 0.1]. The later paper [33], which bears the same title and is the published reference, extends the regularity theory to every dimension, up to a singular set of dimension at most $n - 8$ [33, Theorem 0.1 and Corollary 0.2], and reports some of the arguments of [32] for completeness. The regularity of the hull and the minimality of its free boundary are the only results of [32, 33] that we use, whereas the other properties follow from the barrier property by elementary arguments, along the lines of [34, Section 2]. We report the proofs for the reader's convenience, and in order to harmonise them with the notation of the present paper; the reader who is familiar with these works may safely take Theorem 2.2 for granted and proceed to Section 4. We recall the statement.

**Theorem 2.2** (Structure of the Mean-Convex Hull)**.** *Let $\Omega \subset \mathbb{R}^3$ be a bounded open set with smooth boundary. Then the mean-convex hull $\Omega^{\mathrm{mc}}$ of $\overline{\Omega}$ is a compact set with boundary of class $C^{1,1}$, and the following properties hold, where $\Omega^{\mathrm{co}}$ is the convex hull of $\overline{\Omega}$.*

(i) $\overline{\Omega} \subset \Omega^{\mathrm{mc}} \subset \Omega^{\mathrm{co}}$.

(ii) *$\partial\Omega^{\mathrm{mc}} \setminus \partial\Omega$ is a smooth minimal surface.*

(iii) *On the contact set $\partial\Omega \cap \partial\Omega^{\mathrm{mc}}$, the exterior normals of $\partial\Omega$ and $\partial\Omega^{\mathrm{mc}}$ coincide everywhere, and their mean curvatures coincide almost everywhere with respect to the standard surface measure.*

(iv) *$\Omega^{\mathrm{mc}}$ is strictly outward minimising, i.e. $|\partial\Omega^{\mathrm{mc}}| \leq \mathrm{P}(F)$ for every bounded set $F \supset \Omega^{\mathrm{mc}}$ of finite perimeter, with equality only if $F$ coincides with $\Omega^{\mathrm{mc}}$ up to a negligible set. In particular, $|\partial\Omega^{\mathrm{mc}}| \leq |\partial\Omega^{\mathrm{co}}|$, with equality if and only if $\Omega^{\mathrm{mc}} = \Omega^{\mathrm{co}}$.*

(v) *$\partial\Omega^{\mathrm{mc}}$ is mean-convex, i.e. its mean curvature is nonnegative almost everywhere with respect to the standard surface measure. In particular, by (iii), the mean curvature of $\partial\Omega$ is nonnegative almost everywhere on the contact set $\partial\Omega \cap \partial\Omega^{\mathrm{mc}}$.*

Spadaro [32, 33] defines global barriers with respect to a slightly larger class of minimal surfaces than the one considered in Definition 2.1, while Topping [34] also allows disconnected surfaces, which leads to the same notion, since the barrier property can be checked on each connected component. In order to apply Spadaro's regularity theory, we need to know that the resulting hulls coincide, as observed in [34, Remark 2.5]. Let us briefly recall why. A barrier in Spadaro's sense is also a barrier in our sense, so that Spadaro's hull of $\overline{\Omega}$ contains $\Omega^{\mathrm{mc}}$. Conversely, by the regularity theorem below, each connected component of the part of the boundary of Spadaro's hull which is not contained in $\partial\Omega$ is a smooth minimal surface with finite area, whose edge lies in $\overline{\Omega}$, so that it is contained in $\Omega^{\mathrm{mc}}$. Every component of a plane section of the interior of Spadaro's hull, minus $\overline{\Omega}$, is then a flat surface whose edge lies in $\Omega^{\mathrm{mc}}$, and it is therefore contained in $\Omega^{\mathrm{mc}}$ as well. Hence the two hulls coincide. Specialised to $\mathbb{R}^3$, Spadaro's regularity theorem reads as follows.

**Theorem 3.1** (Regularity of the Mean-Convex Hull, [32, Theorem 0.1], [33, Theorem 0.1 and Corollary 0.2])**.** *Let $E \subset \mathbb{R}^3$ be a compact set with boundary of class $C^{1,1}$. Then its mean-convex hull is a compact set with boundary of class $C^{1,1}$, and the part of its boundary which is not contained in $\partial E$ is a smooth minimal surface.*

Applied to $E = \overline{\Omega}$, this gives the regularity of $\Omega^{\mathrm{mc}}$ and item (ii) of Theorem 2.2.

## 3.1. Consequences of the barrier property.

Three properties of $\Omega^{\mathrm{mc}}$ follow directly from the fact that it is a global barrier: it is contained in the convex hull, its plane sections have no holes, and its complement is connected. The second property is the geometric input for Topping's comparison.

**Lemma 3.2.** *Let $\Omega \subset \mathbb{R}^3$ be a bounded open set with smooth boundary. Then the following properties hold.*

(a) $\Omega^{\mathrm{mc}} \subset \Omega^{\mathrm{co}}$.

(b) *If $\gamma \subset \Omega^{\mathrm{mc}}$ is a Jordan curve contained in an affine plane $P$, then the bounded component of $P \setminus \gamma$ is contained in $\Omega^{\mathrm{mc}}$.*

(c) *$\mathbb{R}^3 \setminus \Omega^{\mathrm{mc}}$ is connected.*

*Proof.* (a) Since $\Omega^{\mathrm{mc}}$ is the smallest global barrier containing $\overline{\Omega}$, it is sufficient to check that every closed half-space $S = \{\ell \leq a\}$ containing $\overline{\Omega}$, with $\ell$ linear, is a global barrier. Let then $\Sigma$ be a surface as in the definition, with edge in $S$. The restriction of $\ell$ to $\Sigma$ is harmonic, and $\overline{\Sigma}$ is compact. If the maximum of $\ell$ on $\overline{\Sigma}$ were attained only at points of $\Sigma$, the strong maximum principle would force $\ell$ to be constant on the connected surface $\Sigma$, hence also on its edge, which is non-empty since there are no closed minimal surfaces in $\mathbb{R}^3$. Thus the maximum is attained on the edge, and $\ell \leq a$ on $\Sigma$.

(b) The bounded component of $P \setminus \gamma$ is an open planar disc, hence a bounded, connected, flat surface with finite area, whose edge is $\gamma \subset \Omega^{\mathrm{mc}}$. By the barrier property, it is contained in $\Omega^{\mathrm{mc}}$.

(c) Suppose by contradiction that $V$ is a bounded connected component of $\mathbb{R}^3 \setminus \Omega^{\mathrm{mc}}$. Pick $q \in V$, a plane $P$ through $q$, and let $D$ be the connected component of $P \cap V$ containing $q$. Then $D$ is a bounded, connected, flat surface with finite area, and its edge lies in $\partial V \subset \Omega^{\mathrm{mc}}$. By the barrier property $D \subset \Omega^{\mathrm{mc}}$, which is absurd since $q \in D \setminus \Omega^{\mathrm{mc}}$. Hence $\mathbb{R}^3 \setminus \Omega^{\mathrm{mc}}$ has no bounded components and, having exactly one unbounded component, it is connected. $\square$

## 3.2. The contact set.

Item (iii) of Theorem 2.2 is a general fact about $C^{1,1}$ surfaces touching from one side.

**Lemma 3.3.** *Let $\Omega \subset \mathbb{R}^3$ be a bounded open set with smooth boundary. On the contact set $\partial\Omega \cap \partial\Omega^{\mathrm{mc}}$ the exterior normals of $\partial\Omega$ and $\partial\Omega^{\mathrm{mc}}$ coincide, and their mean curvatures coincide almost everywhere with respect to the standard surface measure.*

*Proof.* Let $p \in \partial\Omega \cap \partial\Omega^{\mathrm{mc}}$. Since $\overline{\Omega} \subset \Omega^{\mathrm{mc}}$ and both boundaries are of class $C^1$, they are tangent at $p$ with the same exterior normal, say $e_3$. Near $p$ we write $\partial\Omega$ and $\partial\Omega^{\mathrm{mc}}$ as graphs $x_3 = f(x')$ and $x_3 = g(x')$ over a small disc in $\mathbb{R}^2$, with $f$ smooth, $g$ of class $C^{1,1}$ and $f \leq g$. The nonnegative function $g - f$ is of class $C^{1,1}$ and vanishes on the projection $Z$ of the contact set, so that its gradient vanishes on $Z$. Each partial derivative $\partial_i(g-f)$ is Lipschitz and vanishes on $Z$; since the gradient of a Lipschitz function vanishes almost everywhere on its zero set, we get $D^2(g-f)=0$ almost everywhere on $Z$. Hence the two graphs have the same second fundamental form, and in particular the same mean curvature, almost everywhere on the contact set. □

### 3.3. Outward minimality.

The barrier property also implies that the area of $\Omega^{\mathrm{mc}}$ cannot be decreased by enlarging the set: any such enlargement would produce a minimal surface with edge in $\Omega^{\mathrm{mc}}$ lying outside $\Omega^{\mathrm{mc}}$.

**Lemma 3.4.** *Let $\Omega \subset \mathbb{R}^3$ be a bounded open set with smooth boundary. Then $\Omega^{\mathrm{mc}}$ is strictly outward minimising, i.e. $|\partial\Omega^{\mathrm{mc}}| \leq \mathrm{P}(F)$ for every bounded set $F \supset \Omega^{\mathrm{mc}}$ of finite perimeter, with equality only if $F$ coincides with $\Omega^{\mathrm{mc}}$ up to a negligible set.*

*Proof.* Let $m$ be the infimum of $\mathrm{P}(F)$ over all bounded sets $F$ of finite perimeter containing $\Omega^{\mathrm{mc}}$ up to a negligible set. We first show that $m$ is attained. Fix an open ball $B = B_r(b)$ containing $\Omega^{\mathrm{mc}}$. Balls are outward minimising: indeed, the vector field $Y(x) = (x-b)/\max\{r, |x-b|\}$ satisfies $|Y| \leq 1$, $\operatorname{div} Y \geq 0$ almost everywhere and $Y = \nu_B$ on $\partial B$, so that the Gauss–Green formula gives, for every bounded set $G \supset B$ of finite perimeter,

$$\mathrm{P}(G) \ \geq \ \int_G \operatorname{div} Y \, \mathrm{d}x \ \geq \ \int_B \operatorname{div} Y \, \mathrm{d}x \ = \ \mathrm{P}(B).$$

Combining this with the submodularity of the perimeter, we obtain $\mathrm{P}(F \cap B) \leq \mathrm{P}(F) + \mathrm{P}(B) - \mathrm{P}(F \cup B) \leq \mathrm{P}(F)$ for every admissible $F$. Hence a minimising sequence can be chosen inside $B$, and by compactness and lower semicontinuity of the perimeter there exists a bounded set $F_0$, containing $\Omega^{\mathrm{mc}}$ up to a negligible set, with $\mathrm{P}(F_0) = m$.

Let now $F_0$ be any bounded set of finite perimeter containing $\Omega^{\mathrm{mc}}$ up to a negligible set, with $\mathrm{P}(F_0) = m$. We normalise $F_0$ in such a way that its topological boundary coincides with the support of the measure $|D\chi_{F_0}|$. Since every compactly supported variation of $F_0$ in the open set $U := \mathbb{R}^3 \setminus \Omega^{\mathrm{mc}}$ preserves the constraint and the boundedness, $F_0$ is locally perimeter minimising in $U$. By the regularity theory for perimeter minimisers in dimension three [24, Theorem 28.1(i) and Chapter 27], $\partial F_0 \cap U$ is then a smooth embedded minimal surface, bounded and with finite area. Each of its connected components is relatively closed in $U$, so that its edge lies in $\partial\Omega^{\mathrm{mc}}$. By the barrier property, it should be contained in $\Omega^{\mathrm{mc}}$, which is impossible. Hence $\partial F_0 \cap U = \emptyset$, that is, $D\chi_{F_0} = 0$ in $U$. The open set $U$ is connected by Lemma 3.2(c), so that $\chi_{F_0}$ is almost everywhere constant on it, and the constant is zero because $F_0$ is bounded. Therefore $F_0$ coincides with $\Omega^{\mathrm{mc}}$ up to a negligible set. Since $\partial\Omega^{\mathrm{mc}}$ is of class $C^{1,1}$, we have $\mathrm{P}(\Omega^{\mathrm{mc}}) = |\partial\Omega^{\mathrm{mc}}|$, and we conclude that $|\partial\Omega^{\mathrm{mc}}| = m \leq \mathrm{P}(F)$ for every bounded set $F \supset \Omega^{\mathrm{mc}}$ of finite perimeter, with equality only if $F$ coincides with $\Omega^{\mathrm{mc}}$ up to a negligible set. □

### 3.4. Mean convexity.

Finally, outward minimality forces the mean curvature of $\partial\Omega^{\mathrm{mc}}$ to be nonnegative, by a first variation argument.

**Lemma 3.5.** *Let $\Omega \subset \mathbb{R}^3$ be a bounded open set with smooth boundary. Then the mean curvature of $\partial\Omega^{\mathrm{mc}}$ is nonnegative almost everywhere with respect to the standard surface measure.*

*Proof.* Since $\nu$ is continuous on $\partial\Omega^{\mathrm{mc}}$, we can find a smooth vector field $N$ on $\mathbb{R}^3$ such that $\langle N \,|\, \nu \rangle \geq \frac{1}{2}$ on $\partial\Omega^{\mathrm{mc}}$. Let $\psi \geq 0$ be a smooth function with compact support, and let $(\Phi_t)_{t \in \mathbb{R}}$ be the flow of the vector field $X := \psi N$. We claim that $\Phi_t(\Omega^{\mathrm{mc}}) \supset \Omega^{\mathrm{mc}}$ for every $t \geq 0$, i.e. that the backward flow does not leave $\Omega^{\mathrm{mc}}$. At the points of $\partial\Omega^{\mathrm{mc}}$ where $\psi > 0$, the field $X$ is strictly outgoing, since $\langle X \,|\, \nu \rangle \geq \psi/2 > 0$; at the points where $\psi = 0$, the field $X$ vanishes, and these points are stationary, by uniqueness for the flow. If a backward trajectory starting in $\Omega^{\mathrm{mc}}$ left $\Omega^{\mathrm{mc}}$, then at the first exit time it would lie on $\partial\Omega^{\mathrm{mc}}$, at a point which is not stationary, and where it should therefore enter $\Omega^{\mathrm{mc}}$ backwards in time, because $\partial\Omega^{\mathrm{mc}}$ is of class $C^1$ and $X$ is strictly outgoing there. This contradiction proves the claim. By Lemma 3.4, the function $t \mapsto |\partial\Phi_t(\Omega^{\mathrm{mc}})|$ attains its minimum on $[0, +\infty)$ at $t = 0$, and therefore its right derivative at $t = 0$ is nonnegative. By the first variation formula, which holds for boundaries of class $C^{1,1}$ with the same proof as in the smooth case, this derivative equals

$$\int_{\partial\Omega^{\mathrm{mc}}} \mathrm{div}_{\partial\Omega^{\mathrm{mc}}} X \, \mathrm{d}\sigma = \int_{\partial\Omega^{\mathrm{mc}}} \mathrm{H} \, \langle X \,|\, \nu \rangle \, \mathrm{d}\sigma = \int_{\partial\Omega^{\mathrm{mc}}} \mathrm{H} \, \psi \, \langle N \,|\, \nu \rangle \, \mathrm{d}\sigma,$$

where we used that the integral of the tangential divergence of the tangential part of $X$ vanishes, as in the proof of Lemma 4.1 below. Hence $\int_{\partial\Omega^{\mathrm{mc}}} \mathrm{H} \, \psi \, \langle N \,|\, \nu \rangle \, \mathrm{d}\sigma \geq 0$ for every smooth $\psi \geq 0$. Since $\langle N \,|\, \nu \rangle$ is continuous and bounded away from zero on $\partial\Omega^{\mathrm{mc}}$, by density this gives $\int_{\partial\Omega^{\mathrm{mc}}} \mathrm{H} \, \varphi \, \mathrm{d}\sigma \geq 0$ for every continuous function $\varphi \geq 0$ on $\partial\Omega^{\mathrm{mc}}$, and the claim follows. $\square$

We are now in a position to conclude.

*Proof of Theorem 2.2.* The regularity of $\Omega^{\mathrm{mc}}$ and item (ii) follow from Theorem 3.1, item (i) from Lemma 3.2(a), item (iii) from Lemma 3.3, item (iv) from Lemma 3.4, applied in particular to $F = \Omega^{\mathrm{co}}$, which contains $\Omega^{\mathrm{mc}}$ by item (i) (in the equality case, $\Omega^{\mathrm{mc}}$ and $\Omega^{\mathrm{co}}$ coincide up to a negligible set, hence they coincide, since both are the closure of their interior), and item (v) from Lemma 3.5, combined with item (iii). $\square$

**Remark 3.6.** *The mean-convex hull is in general strictly larger than the strictly outward minimising hull $\Omega^*$ considered in* [20, 2]*. For instance, let $\Gamma$ be the unit circle in the plane $\{x_3 = 0\}$, let $s$ be the distance from $\Gamma$, and let $T_\varepsilon = \{s < \varepsilon\}$ be a thin solid torus. By Lemma 3.2(b), $\overline{T_\varepsilon}^{\,\mathrm{mc}}$ contains the horizontal discs spanned by the horizontal circles in $\overline{T_\varepsilon}$, so that its equatorial section is a disc. On the other hand, $T_\varepsilon$ is strictly outward minimising for $\varepsilon$ small, so that $T_\varepsilon^* = T_\varepsilon$, whose equatorial section is an annulus. To see this, let $F_0$ be a bounded set which minimises the perimeter among the bounded sets containing $T_\varepsilon$ up to a negligible set, as in the proof of Lemma 3.4, so that $\mathrm{P}(F_0) \leq |\partial T_\varepsilon| = 4\pi^2\varepsilon$, and let $\Sigma = \partial F_0 \setminus \overline{T_\varepsilon}$ be its free boundary, which is a smooth minimal surface. Fix $0 < \delta < 1/2$. If $\varepsilon < \delta/2$, the monotonicity formula shows that every point of $\Sigma$ at distance at least $\delta$ from $\Gamma$ carries an area at least $\pi\delta^2/4$ in the ball of radius $\delta/2$ around it, which is disjoint from $T_\varepsilon$; for $\varepsilon$ small, this is incompatible with $\mathrm{P}(F_0) \leq 4\pi^2\varepsilon$, so that $\Sigma \subset \{s < \delta\}$. In this region $s$ is smooth, and in cylindrical coordinates, with $\rho$ the distance from the $x_3$-axis, it satisfies $\Delta s = (2\rho - 1)/(\rho s) > 0$. If $\Sigma$ were non-empty, the maximum of $s$ on $\overline{\Sigma}$ would be larger than $\varepsilon$, hence attained at an interior point of $\Sigma$, where $\Sigma$ is tangent to the level set of $s$ and $\nabla s$ is normal to $\Sigma$. Since $|\nabla s| = 1$, we have $D^2 s(\nabla s, \nabla s) = 0$, and since $\Sigma$ is minimal, the Laplacian of $s$ along $\Sigma$ would be equal to $\Delta s > 0$ at a maximum point, which is absurd. Hence $\Sigma = \emptyset$, and, the complement of $\overline{T_\varepsilon}$ being connected, $F_0$ coincides with $T_\varepsilon$ up to a negligible set. Property (b) of Lemma 3.2 is exactly what the outward minimising hull lacks, and it is what makes $\Omega^{\mathrm{mc}}$ suitable for the integral-geometric argument of Section 5.*

## 4. The balance formula

In this section we prove Proposition 2.3, whose statement we recall.

**Proposition 2.3** (Balance Formula)**.** *Let $\Omega \subset \mathbb{R}^3$ be a bounded open set with smooth boundary. Then*

$$\int_{\partial\Omega^{\mathrm{mc}}} \mathrm{H} \, \mathrm{d}\sigma = \int_{\partial\Omega \cap \partial\Omega^{\mathrm{mc}}} \mathrm{H} \, \mathrm{d}\sigma, \tag{2.1}$$

*and, for every $c \in \mathbb{R}^3$,*

$$|\partial\Omega| - |\partial\Omega^{\mathrm{mc}}| = \frac{1}{2} \int_{\partial\Omega \setminus \partial\Omega^{\mathrm{mc}}} \mathrm{H} \, \langle x - c \,|\, \nu \rangle \, \mathrm{d}\sigma, \tag{2.2}$$

*where $\Omega^{\mathrm{mc}}$ is the mean-convex hull of $\overline{\Omega}$ and $\nu$ is the exterior unit normal to $\partial\Omega$.*

The area formula (2.2) is nothing but the difference of the Minkowski integral formulas for $\partial\Omega$ and $\partial\Omega^{\mathrm{mc}}$. Since $\partial\Omega^{\mathrm{mc}}$ is only of class $C^{1,1}$, we first check that the Minkowski formula holds in this generality.

**Lemma 4.1** (Minkowski Formula)**.** *Let $E \subset \mathbb{R}^3$ be the closure of a bounded open set with boundary of class $C^{1,1}$. Then, for every $c \in \mathbb{R}^3$,*

$$2\,|\partial E| = \int_{\partial E} \mathrm{H}\,\langle x - c \,|\, \nu\rangle \,\mathrm{d}\sigma.$$

*Proof.* The tangential part $Z := (x - c) - \langle x - c \,|\, \nu\rangle\nu$ of the position vector is a Lipschitz tangent vector field on $\partial E$. Wherever $\nu$ is differentiable, the tangential part of $D_X Z$ is $X - \langle x - c \,|\, \nu\rangle D_X \nu$, so that

$$\operatorname{div}_{\partial E} Z = 2 - \mathrm{H}\,\langle x - c \,|\, \nu\rangle \qquad \text{almost everywhere on } \partial E.$$

The divergence theorem holds for Lipschitz tangent vector fields on a closed surface of class $C^{1,1}$: in local $C^{1,1}$ charts the metric coefficients $g_{ij}$ are Lipschitz and, setting $g = \det(g_{ij})$, we have $\operatorname{div} Z = g^{-1/2}\partial_i(g^{1/2}Z^i)$ almost everywhere, so that a partition of unity and an integration by parts of Lipschitz functions give $\int_{\partial E} \operatorname{div}_{\partial E} Z \,\mathrm{d}\sigma = 0$. □

*Proof of Proposition 2.3.* We split $\partial\Omega$ into the contact set $\partial\Omega \cap \partial\Omega^{\mathrm{mc}}$ and its complement $\partial\Omega \setminus \partial\Omega^{\mathrm{mc}}$, and $\partial\Omega^{\mathrm{mc}}$ into the same contact set and the minimal surface $\partial\Omega^{\mathrm{mc}} \setminus \partial\Omega$. On the contact set the normals agree and the mean curvatures agree almost everywhere, by Theorem 2.2(iii), whereas the mean curvature vanishes on the minimal part. Therefore

$$\int_{\partial\Omega^{\mathrm{mc}}} \mathrm{H}\,\mathrm{d}\sigma = \int_{\partial\Omega\cap\partial\Omega^{\mathrm{mc}}} \mathrm{H}\,\mathrm{d}\sigma \qquad \text{and} \qquad \int_{\partial\Omega^{\mathrm{mc}}} \mathrm{H}\,\langle x - c \,|\, \nu\rangle \,\mathrm{d}\sigma = \int_{\partial\Omega\cap\partial\Omega^{\mathrm{mc}}} \mathrm{H}\,\langle x - c \,|\, \nu\rangle \,\mathrm{d}\sigma.$$

The first identity is (2.1). By Lemma 4.1, the second one says that $2|\partial\Omega^{\mathrm{mc}}|$ is the integral of $\mathrm{H}\langle x - c \,|\, \nu\rangle$ over the contact set, whereas $2|\partial\Omega|$ is the integral of the same function over the whole of $\partial\Omega$. Subtracting, we obtain (2.2). □

**Remark 4.2.** *One might also try to obtain* (2.2) *by integrating the identity $\operatorname{div}_{\partial\Omega} Z = 2 - \mathrm{H}\langle x - c \,|\, \nu\rangle$ over $\partial\Omega \setminus \partial\Omega^{\mathrm{mc}}$ alone. The resulting boundary terms do not vanish, but they cancel exactly with those produced by integrating $\operatorname{div}_{\partial\Omega^{\mathrm{mc}}} Z = 2$ over the minimal part of $\partial\Omega^{\mathrm{mc}}$, because the two surfaces leave their common boundary tangentially, with the same conormal. The argument above has the advantage of avoiding any discussion of the regularity of this common boundary.*

## 5. Topping's comparison between the two hulls

In this section we prove Theorem 2.4. The content of this section is entirely due to Topping [34], and we report it for the reader's convenience, in order to harmonise the notation and the normalisation of the mean curvature with those of the present paper. The reader who is familiar with [34] may safely take Theorem 2.4 for granted and proceed to Section 6. We also mention that Topping's mean width estimates have been extended by Miura to immersed surfaces, possibly with boundary [27, Theorem 1.1]; here, however, the barrier property, the area comparison and the balance formula concern the boundary of a set, so that only embedded surfaces are relevant. We recall the statement.

**Theorem 2.4** (Comparison of Total Mean Curvatures, [34, proof of Theorem 1.4])**.** *Let $\Omega \subset \mathbb{R}^3$ be a bounded connected open set with smooth boundary. Then*

$$\int_{\partial\Omega^{\mathrm{mc}}} \mathrm{H}\,\mathrm{d}\sigma \;\geq\; \int_{\partial\Omega^{\mathrm{co}}} \mathrm{H}\,\mathrm{d}\sigma,$$

*where $\Omega^{\mathrm{mc}}$ and $\Omega^{\mathrm{co}}$ are the mean-convex hull and the convex hull of $\overline{\Omega}$, respectively, and the total mean curvature of $\Omega^{\mathrm{co}}$ is defined through Cauchy's formula* (1.9).

The idea is to compute the total mean curvature by slicing with planes. For every direction $\theta \in \mathbb{S}^2$, the Euler characteristic of the section of a set by the plane $\{\langle x \,|\, \theta\rangle = t\}$, integrated in $t$, gives a one-dimensional quantity, and averaging it over $\theta$ gives the total mean curvature. For a convex body, every non-empty section is a disc, the integral in $t$ is the width, and we recover Cauchy's formula (1.9). For the mean-convex hull, every non-empty section is a union of discs, so that its Euler characteristic is at least one and the integral in $t$ is at least the width. This is where the barrier property enters, through Lemma 3.2(b).

## 5.1. **A Crofton formula.**

The following formula is classical: under stronger regularity assumptions it can be found in Santaló [28, (4.28), p. 37], and for much less regular sets it is contained in the theory of curvature measures of Federer [11, Theorem 6.13]. We follow the proof of Topping [34, Lemma 2.1], which works directly for boundaries of class $C^{1,1}$. Observe that, with our normalisation of the mean curvature, no factor $\frac{1}{2}$ appears.

**Proposition 5.1** (Crofton Formula)**.** *Let $E \subset \mathbb{R}^3$ be the closure of a bounded open set with boundary of class $C^{1,1}$. Then, for almost every $\theta \in \mathbb{S}^2$, the following holds: for almost every $t \in \mathbb{R}$, the section $E \cap \{\langle x \,|\, \theta\rangle = t\}$ is either empty or a compact planar region, possibly disconnected, bounded by finitely many disjoint Jordan curves of class $C^{1,1}$. We call such sections* regular*. Moreover,*

$$\int_{\partial E} \mathrm{H} \, \mathrm{d}\sigma = \int_{\mathbb{S}^2} \int_{\mathbb{R}} \chi\big(E \cap \{\langle x \,|\, \theta\rangle = t\}\big) \, \mathrm{d}t \, \mathrm{d}\sigma(\theta),$$

*where $\chi$ denotes the Euler characteristic, with the convention $\chi(\emptyset) = 0$.*

*Proof.* For a fixed direction $\theta \in \mathbb{S}^2$, we write $E_t := E \cap \{\langle x \,|\, \theta\rangle = t\}$, and we consider the height function $\ell(x) = \langle x \,|\, \theta\rangle$ on $\partial E$, whose tangential gradient is $\nabla \ell = \theta - \langle \theta \,|\, \nu\rangle \nu$.

*Regular sections.* The critical points of $\ell$ are the points where $\nu = \pm\theta$. Since $\nu$ is Lipschitz, the area formula gives $\int_{\mathbb{S}^2} \#\nu^{-1}(\theta) \, \mathrm{d}\sigma(\theta) = \int_{\partial E} |\kappa_1 \kappa_2| \, \mathrm{d}\sigma < +\infty$, so that for almost every $\theta$ there are finitely many critical points, hence finitely many critical values. For a regular value $t$, the plane meets $\partial E$ transversally along finitely many disjoint Jordan curves of class $C^{1,1}$, and these curves bound the compact planar region $E_t$, unless $E_t$ is empty. By transversality and compactness, $\chi(E_t)$ is locally constant in $t$ away from the finitely many critical values, which in particular gives the measurability of $t \mapsto \chi(E_t)$.

*Gauss–Bonnet on the sections.* Let $n$ be the exterior unit normal of $E_t$ within the plane, $T$ the unit tangent to $\partial E_t$, and define the curvature $\kappa$ of $\partial E_t$ through $D_T T = -\kappa \, n$, so that $\kappa > 0$ on convex outer curves. Each component of $E_t$ is a disc with finitely many holes, so that $\chi(E_t)$ is the number of outer boundary curves minus the number of inner ones, and by Hopf's Umlaufsatz

$$\int_{\partial E_t} \kappa \, \mathrm{d}s = 2\pi \, \chi(E_t).$$

*Relation with the second fundamental form.* Along $\partial E_t$, the vector $T$ is orthogonal to both $\theta$ and $\nu$. Hence $\nu = \langle \nu \,|\, \theta\rangle \theta + \langle \nu \,|\, n\rangle n$, with $\langle \nu \,|\, n\rangle = |\nabla \ell| > 0$, and $T = \pm \, \theta \times \nu / |\theta \times \nu|$. Differentiating the identity $\langle \nu \,|\, T\rangle = 0$ along the curve, we get

$$h(T, T) = -\langle \nu \,|\, D_T T\rangle = \kappa \, |\nabla \ell|$$

at every point where $\nu$ is differentiable; by the coarea formula, for almost every $t$ this is the case at $\mathscr{H}^1$-almost every point of $\partial E_t$. Setting $T_\theta := \theta \times \nu / |\theta \times \nu|$, which is defined away from the finitely many critical points, the coarea formula, applied to the nonnegative function $|h(T_\theta, T_\theta)|$, first gives

$$2\pi \int_{\mathbb{R}} |\chi(E_t)| \, \mathrm{d}t \;\leq\; \int_{\mathbb{R}} \int_{\partial E_t} |\kappa| \, \mathrm{d}s \, \mathrm{d}t \;=\; \int_{\partial E} |h(T_\theta, T_\theta)| \, \mathrm{d}\sigma \;\leq\; |\partial E| \, \|h\|_{L^\infty(\partial E)},$$

so that all the integrals involved are finite, and then

$$\int_{\partial E} h(T_\theta, T_\theta) \, \mathrm{d}\sigma = \int_{\mathbb{R}} \int_{\partial E_t} \frac{h(T_\theta, T_\theta)}{|\nabla \ell|} \, \mathrm{d}s \, \mathrm{d}t = \int_{\mathbb{R}} \int_{\partial E_t} \kappa \, \mathrm{d}s \, \mathrm{d}t = 2\pi \int_{\mathbb{R}} \chi(E_t) \, \mathrm{d}t.$$

*Average over the directions.* Fix $x \in \partial E$ such that $\nu$ is differentiable at $x$, and principal directions $u_1, u_2$ with $u_1 \times u_2 = \nu(x)$. Writing $\theta = \sqrt{1-s^2}\,(\cos\varphi\, u_1 + \sin\varphi\, u_2) + s\,\nu(x)$, Archimedes' theorem gives $\mathrm{d}\sigma(\theta) = \mathrm{d}s\,\mathrm{d}\varphi$, and we have $T_\theta = \sin\varphi\, u_1 - \cos\varphi\, u_2$. Hence

$$\int_{\mathbb{S}^2} h(T_\theta, T_\theta)\,\mathrm{d}\sigma(\theta) = \int_{-1}^{1}\int_0^{2\pi} \left(\kappa_1 \sin^2\varphi + \kappa_2\cos^2\varphi\right)\mathrm{d}\varphi\,\mathrm{d}s = 2\pi\,\mathrm{H}(x).$$

Integrating the identity obtained in the previous step over $\theta \in \mathbb{S}^2$ and using Fubini's theorem, which is legitimate since $|h|$ is bounded, we obtain the claim. $\square$

**Remark 5.2** (Cauchy's Formula)**.** *If $C$ is a convex body with boundary of class $C^{1,1}$, every non-empty section of $C$ is a convex planar body, whose Euler characteristic is equal to one, and the set of $t$ for which the section is non-empty is an interval of length $w_C(\theta)$. Proposition 5.1 then reduces to $\int_{\partial C} \mathrm{H}\,\mathrm{d}\sigma = \int_{\mathbb{S}^2} w_C\,\mathrm{d}\sigma$, which justifies the convention (1.9). For smooth convex bodies this is classical, and it can also be derived from the second Minkowski formula*

$$\int_{\partial C} \mathrm{H}\,\mathrm{d}\sigma = 2\int_{\partial C} \kappa_1\kappa_2\,\langle x - c\,|\,\nu\rangle\,\mathrm{d}\sigma, \tag{5.1}$$

*where $c \in \mathbb{R}^3$ is arbitrary. Indeed, let $s_C(\theta) = \max_{x\in C}\langle x - c\,|\,\theta\rangle$ be the support function of $C$ with respect to $c$, so that $w_C(\theta) = s_C(\theta) + s_C(-\theta)$. If $C$ is smooth and strictly convex, its Gauss map $\nu\colon \partial C \to \mathbb{S}^2$ is a diffeomorphism with Jacobian $\kappa_1\kappa_2$, and $s_C(\nu(x)) = \langle x - c\,|\,\nu(x)\rangle$, so that*

$$\int_{\mathbb{S}^2} w_C\,\mathrm{d}\sigma = 2\int_{\mathbb{S}^2} s_C\,\mathrm{d}\sigma = 2\int_{\partial C}\kappa_1\kappa_2\,\langle x - c\,|\,\nu\rangle\,\mathrm{d}\sigma = \int_{\partial C}\mathrm{H}\,\mathrm{d}\sigma.$$

*The general smooth case follows by approximation, or directly by the area formula. In turn, (5.1) is obtained by integrating over $\partial C$ the identity*

$$\mathrm{div}_{\partial C}\left((\mathrm{H}g - h)(Z)\right) = \mathrm{H} - 2\kappa_1\kappa_2\,\langle x - c\,|\,\nu\rangle,$$

*where $Z$ is the tangential part of $x - c$, $g$ is the induced metric on $\partial C$, and tensors are identified with endomorphisms through $g$. This identity follows from $\nabla Z = g - \langle x - c\,|\,\nu\rangle\, h$, from the Codazzi equations, which say that the Newton tensor $\mathrm{H}g - h$ is divergence free, and from $\mathrm{H}^2 - |h|^2 = 2\kappa_1\kappa_2$.*

## 5.2. Plane sections of the mean-convex hull and proof of Theorem 2.4.

For the mean-convex hull, the plane sections may well be disconnected, but they cannot have holes.

**Lemma 5.3.** *Let $\Omega \subset \mathbb{R}^3$ be a bounded open set with smooth boundary. Then, for every $(\theta, t) \in \mathbb{S}^2 \times \mathbb{R}$ such that the section $\Omega^{\mathrm{mc}} \cap \{\langle x\,|\,\theta\rangle = t\}$ is regular in the sense of Proposition 5.1, every connected component of the section is simply connected. In particular, the Euler characteristic of the section is at least one whenever the section is non-empty.*

*Proof.* Let $P$ be the plane $\{\langle x\,|\,\theta\rangle = t\}$, and suppose by contradiction that a component of $\Omega^{\mathrm{mc}} \cap P$ has a hole. Then $P \setminus \Omega^{\mathrm{mc}}$ has a bounded component $U$, and the outer boundary curve $\gamma$ of $U$ is a Jordan curve contained in $\partial\Omega^{\mathrm{mc}} \cap P$ and enclosing $U$. By Lemma 3.2(b), the disc bounded by $\gamma$, and hence $U$, is contained in $\Omega^{\mathrm{mc}}$, a contradiction. Thus every component of the section is a disc, and the Euler characteristic of the section equals the number of its components. $\square$

*Proof of Theorem 2.4.* Fix a direction $\theta \in \mathbb{S}^2$ for which almost every section $\Omega^{\mathrm{mc}} \cap \{\langle x\,|\,\theta\rangle = t\}$ is regular, which is the case for almost every $\theta$ by Proposition 5.1. Since $\overline{\Omega}$ is connected, its image under $x \mapsto \langle x\,|\,\theta\rangle$ is an interval of length $w_{\overline{\Omega}}(\theta) = w_{\Omega^{\mathrm{co}}}(\theta)$. For every $t$ in this interval, the section $\Omega^{\mathrm{mc}} \cap \{\langle x\,|\,\theta\rangle = t\}$ contains a point of $\overline{\Omega}$, so that its Euler characteristic is at least one for almost every such $t$, by Lemma 5.3; for the other values of $t$, the Euler characteristic is almost everywhere nonnegative, by the same lemma. Hence

$$\int_{\mathbb{R}} \chi\left(\Omega^{\mathrm{mc}} \cap \{\langle x\,|\,\theta\rangle = t\}\right)\mathrm{d}t \;\geq\; w_{\Omega^{\mathrm{co}}}(\theta),$$

and integrating over $\theta \in \mathbb{S}^2$, by Proposition 5.1 and by the definition (1.9), we obtain the desired inequality. This argument corresponds to the final part of [34, (2.15)], combined with [34, Lemma 2.8]. We emphasise that it uses the connectedness of $\Omega$, and not that of $\partial\Omega$, which may well be disconnected. $\square$

## 6. The circumradius estimate

In this section we prove Proposition 2.5. By Cauchy's formula (1.9), the statement says that the mean width of a convex body is at least its circumradius. This is a classical result, first proved by Linhart for polytopes [23], and hence, by approximation, for all convex bodies. It holds in every dimension in the form $V_1(K) \geq 2R(K)$, where $V_1$ is the first intrinsic volume and $R(K)$ the circumradius of the convex body $K$, with equality if and only if $K$ is a segment; see [5, Theorem 1.4(i)]. We include a short proof for the reader's convenience, in the notation of the present paper; the reader who is familiar with this estimate may safely proceed. We recall the statement.

**Proposition 2.5** (Circumradius Estimate)**.** *Let $\Omega \subset \mathbb{R}^3$ be a bounded open set. Then*

$$\int_{\partial\Omega^{\mathrm{co}}} \mathrm{H}\, \mathrm{d}\sigma \;\geq\; 4\pi R_\Omega,$$

*where $\Omega^{\mathrm{co}}$ is the convex hull of $\overline{\Omega}$, whose total mean curvature is defined through Cauchy's formula* (1.9)*, and $R_\Omega$ is the circumradius of $\overline{\Omega}$.*

By (1.9), the left-hand side is the integral of the width of $\overline{\Omega}$ over all the directions. The idea of the proof is that the smallest ball containing $\overline{\Omega}$ touches $\overline{\Omega}$ at points which surround its centre. The width of $\overline{\Omega}$ in every direction is then at least the spread of these points, and the average spread over all the directions can be computed explicitly. We begin with the classical description of the smallest enclosing ball.

**Lemma 6.1.** *Let $\Omega \subset \mathbb{R}^3$ be a bounded open set. Then the closed ball of radius $R_\Omega$ centred at $c_\Omega$ is the unique closed ball of minimal radius containing $\overline{\Omega}$, and $c_\Omega$ lies in the convex hull of the contact set $\overline{\Omega} \cap \partial B_{R_\Omega}(c_\Omega)$. In particular, there are points $p_1, \ldots, p_m \in \overline{\Omega}$, with $m \leq 4$ and $|p_j - c_\Omega| = R_\Omega$, and weights $\mu_1, \ldots, \mu_m > 0$ such that*

$$\sum_{j=1}^m \mu_j = 1 \qquad \textit{and} \qquad \sum_{j=1}^m \mu_j\,(p_j - c_\Omega) = 0.$$

*Proof.* The existence of a ball of minimal radius follows from the continuity and coercivity of the function $c \mapsto \max_{x \in \overline{\Omega}} |x - c|$, its uniqueness from the strict convexity of the function

$$c \;\longmapsto\; \max_{x \in \overline{\Omega}} |x - c|^2 \;=\; |c|^2 + \max_{x \in \overline{\Omega}} \big(|x|^2 - 2\langle x \,|\, c\rangle\big),$$

which is the sum of a strictly convex function and of a maximum of affine functions. Suppose by contradiction that $c_\Omega$ does not belong to the convex hull of the contact set. Then there exist a unit vector $v$ and $\delta > 0$ such that $\langle p - c_\Omega \,|\, v\rangle \geq 2\delta$ for every $p$ in the contact set. The compact set $X' := \{x \in \overline{\Omega} : \langle x - c_\Omega \,|\, v\rangle \leq \delta\}$ does not meet the contact set, so that $\max_{X'} |x - c_\Omega| < R_\Omega$. Moving the centre to $c_\Omega + \varepsilon v$, we get

$$|x - c_\Omega - \varepsilon v|^2 = |x - c_\Omega|^2 - 2\varepsilon\langle x - c_\Omega \,|\, v\rangle + \varepsilon^2 < R_\Omega^2 \qquad \text{for } x \in \overline{\Omega} \setminus X',$$

provided $\varepsilon < 2\delta$, and $|x - c_\Omega - \varepsilon v| < R_\Omega$ for $x \in X'$, provided $\varepsilon$ is small enough. This contradicts the minimality of $R_\Omega$. The last statement follows from Carathéodory's theorem in convex geometry, according to which every point in the convex hull of a set $X \subset \mathbb{R}^3$ is a convex combination of at most four points of $X$ (see e.g. [29, Section 1.1]): it suffices to apply it to the contact set and to discard the points with vanishing weight. $\square$

*Proof of Proposition 2.5.* Let $p_j$ and $\mu_j$ be as in Lemma 6.1. For $\theta \in \mathbb{S}^2$ we set

$$h(\theta) := \max_{x \in \overline{\Omega}} \langle x - c_\Omega \,|\, \theta \rangle \qquad \text{and} \qquad s_j := \langle p_j - c_\Omega \,|\, \theta \rangle, \quad j = 1, \ldots, m.$$

Then $w_{\overline{\Omega}}(\theta) = h(\theta) + h(-\theta)$ and, since $p_j \in \overline{\Omega}$,

$$-h(-\theta) \le s_j \le h(\theta) \qquad \text{for every } j = 1, \ldots, m.$$

Since $\sum_j \mu_j s_j = 0$, the numbers $s_j$ cannot all have the same strict sign, so that $h(\theta) \ge 0$ and $h(-\theta) \ge 0$. Multiplying the two inequalities above and averaging with the weights $\mu_j$, we get

$$0 \le \sum_{j=1}^m \mu_j \big(h(\theta) - s_j\big)\big(h(-\theta) + s_j\big) = h(\theta)h(-\theta) - \sum_{j=1}^m \mu_j s_j^2,$$

where we used again $\sum_j \mu_j s_j = 0$. By the Cauchy–Schwarz inequality and the inequality between geometric and arithmetic means, it follows that

$$\sum_{j=1}^m \mu_j |s_j| \le \Big( \sum_{j=1}^m \mu_j s_j^2 \Big)^{1/2} \le \sqrt{h(\theta)h(-\theta)} \le \tfrac{1}{2}\, w_{\overline{\Omega}}(\theta).$$

Finally, $\int_{\mathbb{S}^2} |\langle v \,|\, \theta \rangle| \, \mathrm{d}\sigma(\theta) = 2\pi |v|$ for every $v \in \mathbb{R}^3$, and $|p_j - c_\Omega| = R_\Omega$ for every $j$. Integrating over $\mathbb{S}^2$ and recalling (1.9), we obtain

$$\int_{\partial \Omega^{\mathrm{co}}} \mathrm{H} \, \mathrm{d}\sigma = \int_{\mathbb{S}^2} w_{\overline{\Omega}} \, \mathrm{d}\sigma \ \ge \ 2 \sum_{j=1}^m \mu_j \int_{\mathbb{S}^2} |\langle p_j - c_\Omega \,|\, \theta \rangle| \, \mathrm{d}\sigma(\theta) = 4\pi R_\Omega,$$

which is the desired inequality. □

**Remark 6.2.** *The proof only uses the compactness of $\overline{\Omega}$. Since $w_X = w_{\mathrm{conv}\, X}$ and the circumradius $R(X)$ of a compact set $X \subset \mathbb{R}^3$ coincides with that of $\mathrm{conv}\, X$, it shows that $\int_{\mathbb{S}^2} w_X \, \mathrm{d}\sigma \ge 4\pi R(X)$ for every compact set $X \subset \mathbb{R}^3$. If $R(X) > 0$, equality holds if and only if $\mathrm{conv}\, X$ is a segment of length $2R(X)$* [5, Theorem 1.4(i)]*: in this case $w_X(\theta) = 2R(X)|\langle \theta \,|\, u \rangle|$ for a unit vector $u$. If $R(X) = 0$, then $X$ is a single point and equality trivially holds. Since $R(X) \ge \frac{1}{2} \operatorname{diam} X$, this improves the estimate $\int_{\mathbb{S}^2} w_X \, \mathrm{d}\sigma \ge 2\pi \operatorname{diam} X$ in* [34, Remark 1.6].

**Disclosure of AI assistance.** On October 26, 2026, after reading Topping [34], the authors asked ChatGPT-6 Astra whether Theorem 2.4 could have implications for the Minkowski inequality for mean-convex sets. The model suggested an affirmative answer through a simple combination of the circumradius estimates and the balance formula. The authors subsequently examined and developed this argument and explored its implications.

Claude Opus 5.5 was used to generate the manuscript text from the authors' handwritten notes, under their close supervision and with particular attention to the clarity and transparency of the conceptual structure. The authors carefully reviewed and revised the resulting text and take full responsibility for the entire content of the manuscript.

**Added Note.** While this paper was being completed, we learned of the very recent preprint of J. Li and X. Li [22], where the Minkowski inequality is proved, with a different method, for smooth embedded spheres with positive mean curvature.

Dipartimento di Matematica “Tullio Levi-Civita”, Università degli Studi di Padova, via Trieste 63, 35121 Padova, Italy

*Email address*: `mattia.fogagnolo@unipd.it`

Dipartimento di Matematica, Università degli Studi di Trento, via Sommarive 14, 38123 Povo (TN), Italy

*Email address*: `lorenzo.mazzieri@unitn.it`